\documentclass[11pt,reqno]{amsart}
\usepackage{amssymb,mathtools}

\usepackage{hyperref}
\usepackage{amsrefs}

\newtheorem{theorem}{Theorem}[section]

\newtheorem{corollary}[theorem]{Corollary}
\theoremstyle{definition}

\theoremstyle{remark}
\newtheorem{remark}[theorem]{Remark}

\newcommand{\Bow}{\mathop{\mathsf{Bow}}\nolimits}
\newcommand{\Wal}{\mathop{\mathsf{Wal}}\nolimits}

\newcommand{\var}{\operatorname{var}}

\newcommand{\Lop}{\mathcal L}

\newcommand{\one}{\mathbf 1}
\newcommand{\N}{\mathbb N}

\newcommand{\Prs}{\mathtt P}

\newcommand{\diff}{\,d}

\numberwithin{equation}{section}

\title[Continuous eigenfunctions of the Ruelle operator]
{Continuous eigenfunctions of the\\ Ruelle operator}
\author{Evgeny Verbitskiy}
\address{Mathematical Institute, Leiden University, The Netherlands, and
Korteweg-de Vries Institute for Mathematics, University of Amsterdam,
The Netherlands}
\email{evgeny@math.leidenuniv.nl}
\subjclass[2020]{Primary 37D35; Secondary 37A60, 47B65, 82B20}
\keywords{Ruelle operator, Bowen condition, continuous eigenfunctions,
Markov operators, Dyson model}

\begin{document}
\begin{abstract}
We give a necessary and sufficient condition for the Ruelle operator
associated with a continuous potential $\phi$ to admit a strictly positive
continuous eigenfunction. For a local homeomorphism of a compact
metric space with dense backward orbits, such an eigenfunction exists
at $\lambda>0$ if and only if $\lambda^{-n}\Lop_\phi^n\one$ is
uniformly bounded above and away from zero. The criterion follows from a
fixed-point principle for positive irreducible operators on spaces of
continuous functions, motivated by existence criteria for invariant
densities of Markov operators and the semicontinuous-envelope method.
We derive two consequences. First, for a
topologically exact, positively expansive local homeomorphism, every
potential satisfying Bowen's condition has a continuous eigenfunction.
This answers a question of Walters and yields the full Ruelle
convergence theorem for such potentials. On mixing one-sided subshifts
of finite type, every invariant Bowen--Gibbs measure is therefore
a $g$-measure. Second, for the ferromagnetic Dyson potential with
$1<\alpha\le3/2$, the transfer operator has no nonzero nonnegative
continuous eigenfunction at any inverse temperature $\beta>0$.
Thus the threshold $3/2$ in the recent existence theorems is sharp.
\end{abstract}
\maketitle

\section{Introduction}

How much regularity of a potential is needed for the Ruelle operator
to have a strictly positive continuous eigenfunction? This question
originates in the study of one-dimensional lattice gases \cite{Ruelle}
and equilibrium states in hyperbolic dynamics \cite{Bowen}.
Ruelle's theorem, first established under stronger regularity
hypotheses, applies in particular to H\"older potentials. Walters
\cite{W75} extended the convergence theorem to potentials of summable
variations and subsequently \cite{W78}*{Theorem~8} to a weaker
condition, now known as Walters' condition.

Throughout the paper, $X$ is a compact metric space with metric $d$,
and $T:X\to X$ is a surjective local homeomorphism. The reader may
keep in mind the one-sided full shift over a finite alphabet. For
$\phi,f\in C(X)$ put
\[
 S_n\phi=\sum_{j=0}^{n-1}\phi\circ T^j,\qquad
 \Lop_\phi f(x)=\sum_{Ty=x}e^{\phi(y)}f(y).
\]
The Ruelle operator $\Lop_\phi$ is a positive linear operator on
$C(X)$. Its dual $\Lop_\phi^*$ acts on finite Borel measures by
$(\Lop_\phi^*\eta)(f)=\eta(\Lop_\phi f)$, where
$\eta(f)=\int f\diff\eta$. By the Schauder--Tychonoff theorem, there
always exists an \emph{eigenprobability}, that is, a Borel probability
measure $\nu$ with $\Lop_\phi^*\nu=\lambda\nu$ for some $\lambda>0$.

The classical theory is developed for maps which are, in addition,
\emph{positively expansive} (for some $\delta_0>0$, the inequalities
$d(T^jx,T^jy)\le\delta_0$ for all $j\ge0$ imply $x=y$) and
\emph{topologically exact} (for each nonempty open $V\subset X$ there
is $N$ with $T^N(V)=X$). This is the setting of Walters \cite{W01}; it
includes topologically mixing one-sided subshifts of finite type and
$C^1$ expanding maps of compact connected manifolds. In this setting
every eigenprobability has the same eigenvalue
$\lambda=\exp\Prs(T,\phi)$, where $\Prs(T,\phi)$ denotes the
topological pressure of $\phi$.

For $f\in C(X)$ and $n\ge1$, denote by
$v_n(f,\delta)=\sup_{d_n(x,y)\le\delta}|f(x)-f(y)|$
the variation of $f$ on Bowen balls, where
\[
 d_n(x,y)=\max_{0\le k<n} d(T^kx,T^ky).
\]
A potential $\phi$ satisfies
Walters' condition ($\phi\in\Wal(X,T)$) or Bowen's condition
($\phi\in\Bow(X,T)$) if, respectively,
\[
 \lim_{m\to\infty}\sup_{n\ge1}v_{n+m}(S_n\phi,\delta)=0,
 \qquad
 \sup_{n\ge1}v_n(S_n\phi,\delta)<\infty
\]
for some $\delta>0$.
Both definitions are unchanged by replacing the metric by a compatible
one. For a one-sided subshift over a finite alphabet with its usual
symbolic metric, these are equivalently the familiar conditions
\[
 \lim_{m\to\infty}\sup_n\var_{n+m}(S_n\phi)=0,
 \qquad B(\phi):=\sup_n\var_n(S_n\phi)<\infty,
\]
where $\var_n(f)$ is the supremum of $|f(x)-f(y)|$ over pairs agreeing
in their first $n$ coordinates. For the Bowen condition, any fixed
extra number of matching coordinates can be removed at the cost of
a bounded number of terms in the Birkhoff sum. In this setting, every potential of summable variations satisfies
Walters' condition, and Walters' condition implies Bowen's condition.

For an exact $T$ as above and $\phi\in\Wal(X,T)$, Walters' theorem
(\cite{W78}*{Theorem~8}, \cite{W01}*{Theorem~1.1}) gives a unique
eigenprobability $\nu$ and a strictly positive continuous eigenfunction
$h$, normalized by $\nu(h)=1$, at the eigenvalue
$\lambda=\exp\Prs(T,\phi)$. Moreover, for every $f\in C(X)$,
\begin{equation}\label{eq:uniform}
 \lambda^{-n}\Lop_\phi^n f\longrightarrow h\,\nu(f)
 \quad\text{uniformly on }X.
\end{equation}
An equilibrium state is a $T$-invariant probability $\mu$ satisfying $h_\mu(T)+\mu(\phi)=\Prs(T,\phi)$. The measure $\mu=h\nu$ is the unique equilibrium state.

\medskip

We now turn to two situations in which an eigenfunction is known to
exist, but only in a measurable sense, beyond the reach of Walters'
theorem. A priori it is not clear whether the lack of continuity is
a genuine phenomenon or an artefact of the methods used.

\medskip
The first is the class of potentials satisfying Bowen's condition.
The condition was introduced by Bowen in \cite{Bowen1974}, where he
proved that, for an expansive homeomorphism
with the specification property, every potential satisfying it has
a unique equilibrium state $\mu$. Moreover, he showed that for every
sufficiently small $\delta>0$ there is $C_\delta\ge1$ such that
for all $x\in X$ and all $n\ge1$,
\begin{equation}\label{eq:bg}
 C_\delta^{-1}\le
 \frac{\mu(B_n(x,\delta))}
 {\exp(S_n\phi(x)-n\Prs(T,\phi))}
 \le C_\delta,
\end{equation}
where $B_n(x,\delta)=\{y:d_n(x,y)<\delta\}$ is a Bowen ball. This
property now often serves as the definition of a Gibbs measure in
dynamical systems. We call it the \emph{Bowen--Gibbs property}, to
distinguish it from the Gibbs property in the sense of Dobrushin,
Lanford and Ruelle (DLR) in statistical mechanics.

For positively expansive, topologically exact local homeomorphisms,
Walters \cite{W01} proved that for every $\phi\in\Bow(X,T)$ the Ruelle
operator has a unique eigenprobability $\nu$ and a positive measurable
eigenfunction $h$ bounded above and away from zero. With $\nu(h)=1$,
the unique equilibrium state $\mu=h\nu$ is exact, and
$\lambda^{-n}\Lop_\phi^n f\to h\nu(f)$ in $L^p(\nu)$ for $1\le p<\infty$.

The question whether the eigenfunction can always be chosen continuous was left
open in \cite{W01}*{p.~347} and was recently raised again in
\cite{JOP}*{Remark~4}. For one explicit family
of potentials, the answer was known to be positive. Namely, on the full
shift over the alphabet $\{0,1\}$, Walters \cite{W07} introduced a space
$R(X)$ of continuous functions determined by the initial blocks
of identical symbols and showed
that every $\phi\in R(X)\cap\Bow(X,T)$ has a strictly positive
continuous eigenfunction.

\medskip
The second example comes from statistical mechanics. On the full
shift $X=\{-1,+1\}^{\N_0}$ consider the \emph{Dyson potentials}
\[
 \phi(x)=\beta\sum_{k\ge1}\frac{x_0x_k}{k^\alpha},
 \qquad \alpha>1,\ \beta>0,
\]
which describe one-dimensional long-range Ising spin systems in which
spins at distance $k$ interact with strength $k^{-\alpha}$ at
inverse temperature $\beta$. Here $\var_n(\phi)$ is of order
$n^{1-\alpha}$. For these potentials, summability of variations,
Walters' condition and Bowen's condition are each equivalent to $\alpha>2$.
For $\alpha>2$, it follows that $\phi$ has
a unique equilibrium state for every $\beta>0$.
For $1<\alpha<2$, Dyson \cite{Dyson1969} proved that the model
undergoes a phase transition. Fr\"ohlich and Spencer \cite{FS1982}
proved the same for $\alpha=2$. In both cases there is a critical
inverse temperature $0<\beta_c(\alpha)<\infty$ such that $\phi$
has a unique equilibrium state for $\beta<\beta_c(\alpha)$, and
several equilibrium states for $\beta>\beta_c(\alpha)$.
Here we use the Gibbs variational principle for the two-sided
interaction \cite{Georgii}*{Chapter~15}. Projection to the nonnegative
coordinates and natural extension give a bijection between the
invariant measures of the two shifts, preserving both entropy and
the mean interaction energy per site.

For $3/2<\alpha\le2$ and $\beta<\beta_c(\alpha)$, Johansson,
\"Oberg and Pollicott \cite{JOP}*{Theorem~2} proved the existence
of a strictly positive continuous eigenfunction.
For $1<\alpha\le3/2$, van Enter et al.~\cite{EFMV}*{Theorem~C}
established the existence of a nonnegative integrable eigenfunction
for sufficiently small $\beta>0$. Makhmudov \cite{Makh}*{Theorem~A(ii)}
extended this result to all $0<\beta<\beta_c(\alpha)$.
Whether a strictly positive continuous eigenfunction exists in this
range remained open (see \cite{JOP}*{Remark~7} and
\cite{Makh}*{Remark~1.2}).

For both Bowen and Dyson potentials, the question is whether the
Ruelle operator admits a strictly positive continuous eigenfunction.
In the setting of Walters' theorem, our criterion gives an affirmative
answer for every potential in the Bowen class. For Dyson potentials
with $1<\alpha\le3/2$, it gives a negative answer for every $\beta>0$.

The difficulty in the Bowen case is that the usual distortion
estimate gives uniform two-sided bounds on the normalized iterates
$\lambda^{-n}\Lop_\phi^n\one$ without directly establishing their
equicontinuity. The standard quasi-compactness arguments
\cite{Hennion} are not available either: already on the full shift,
the unit ball of $\Bow(X,T)$ in its natural norm
$\|\phi\|_\infty+B(\phi)$ is not relatively compact in $C(X)$.
Indeed, if $u$ is the indicator of a proper one-symbol cylinder,
the functions $(u\circ T^{2j}-u\circ T^{2j+1})/3$, $j\ge0$, belong
to the unit ball by telescoping. Their pairwise distances in the
supremum norm are $2/3$.
Our approach draws on the classical theory of Markov operators
(Section~\ref{sec:markov}).

\medskip
Our main result requires only continuity of the potential.

\begin{theorem}\label{thm:criterion}
Let $T:X\to X$ be a surjective local homeomorphism of a compact
metric space such that every point has a dense backward orbit,
that is, $\bigcup_{n\ge0}T^{-n}\{x\}$ is dense for every $x\in X$.
Let $\phi\in C(X)$ and $\lambda>0$. Then the following conditions are
equivalent:
\begin{enumerate}
 \item there exists a strictly positive $h\in C(X)$ with
 $\Lop_\phi h=\lambda h$;
 \item there exist constants $0<c\le C<\infty$ such that
 for all $x\in X$ and all $n\ge0$,
 \[
  c\le\lambda^{-n}\Lop_\phi^n\one(x)\le C.
 \]
\end{enumerate}
Furthermore, the eigenfunction $h$ in \textup{(1)} is unique up to
a scalar.
\end{theorem}

The implication (1)$\Rightarrow$(2) follows immediately from the inequalities
$$
\frac {h(x)}{\max h} \le 1\le \frac {h(x)}{\min h}.
$$
The converse is the main point. Under (2), Walters' construction
\cite{W01}*{Theorem~4.1} yields a measurable eigenfunction bounded
above and away from zero (see Section~\ref{sec:markov}).
We show that the same bounds on the iterates ensure the existence
of a strictly positive continuous eigenfunction
(see also Remark~\ref{rem:upgrade}).
We obtain Theorem~\ref{thm:criterion} as a special case of a fixed-point
principle for positive irreducible operators on spaces of continuous
functions (Theorem~\ref{thm:topological}), which should be viewed as a natural
topological counterpart of the classical existence criteria for
invariant densities of Markov operators.
Moreover, we will see that (2) can hold for
continuous potentials which do not necessarily satisfy the Bowen condition.

In view of the remark above, Theorem~\ref{thm:criterion} applies to
potentials satisfying Bowen's condition and thus gives an affirmative
answer to Walters' question.

\begin{theorem}\label{thm:main}
Let $T:X\to X$ be a positively expansive, topologically exact local
homeomorphism of a compact metric space, and let $\phi\in\Bow(X,T)$.
There are a unique eigenprobability $\nu$ and a unique strictly positive
$h\in C(X)$, normalized by $\nu(h)=1$, such that
\[
 \Lop_\phi h=\lambda h,\qquad
 \Lop_\phi^*\nu=\lambda\nu,\qquad
 \lambda=\exp\Prs(T,\phi).
\]
The unique equilibrium
state $\mu=h\nu$ is exact and the convergence \eqref{eq:uniform} is uniform.
\end{theorem}

For symbolic systems, we also have the following somewhat surprising
corollary: all Bowen--Gibbs measures are in fact $g$-measures.

\begin{corollary}\label{cor:g}
Let $X$ be a topologically mixing one-sided subshift of finite type,
and let $\mu$ be a shift-invariant Bowen--Gibbs measure. Thus there
exist $\phi\in C(X)$ and $C\ge1$ such that for all $x\in X$ and
all $n\ge1$,
\begin{equation}\label{eq:bgcyl}
 C^{-1}\le
 \frac{\mu([x_0\ldots x_{n-1}])}
 {\exp(S_n\phi(x)-n\Prs(T,\phi))}
 \le C,
\end{equation}
where $[x_0\ldots x_{n-1}]=\{y\in X:y_i=x_i,\ 0\le i<n\}$ is the
cylinder of length $n$ containing $x$. Then $\mu$ is a $g$-measure:
there exists a continuous function $g:X\to(0,1]$ with
$\sum_{Ty=x}g(y)=1$ for all $x\in X$, such that for $\mu$-almost every $x$,
\[
 \mu(x_0\,|\,x_1,x_2,\ldots)=g(x).
\]
Equivalently, for all $f\in C(X)$,
\[
 \int f\diff\mu=\int\sum_{Ty=x}g(y)f(y)\diff\mu(x).
\]
\end{corollary}

We now use the necessary condition in Theorem~\ref{thm:criterion}
to rule out continuous positive eigenfunctions for the Dyson model.

\begin{theorem}\label{thm:dysonmain}
Let $\phi(x)=\beta \sum_{k\ge1}x_0x_k k^{-\alpha}$ be the Dyson
potential with $\alpha>1$.
If $1<\alpha\le3/2$ and $\beta>0$, then the operator
 $\Lop_\phi$ has no nonzero nonnegative continuous eigenfunction.
\end{theorem}

This settles the conjecture in \cite{EFMV}, including the endpoint
$\alpha=3/2$ (see also \cite{JOP}*{Remark~7}).

\subsection*{Organization of the paper}
Section~\ref{sec:markov} recalls Walters' construction and its
connection with invariant densities of Markov operators.
Section~\ref{sec:continuity} uses semicontinuous envelopes to prove
a fixed-point criterion for positive operators on $C(K)$ and
derives Theorem~\ref{thm:criterion}. Section~\ref{sec:applications}
proves Theorem~\ref{thm:main} and Corollary~\ref{cor:g} and applies
the theorem to the geometric potential of an expanding map.
Section~\ref{sec:dyson} expresses the criterion on the full shift
in terms of partition functions and proves Theorem~\ref{thm:dysonmain}.

\section{Measurable eigenfunctions and Markov operators}\label{sec:markov}

Let us start by recalling Walters' construction of bounded measurable
eigenfunctions.
Under the assumptions of Theorem~\ref{thm:main}, Walters first
established that there exists $C>1$ such that the inequality
\begin{equation}\label{eq:orbit}
\frac 1C \le \frac {\Lop_\phi^n \one(x)}{\lambda^n}\le C
\end{equation}
holds for all $x\in X$ and all $n\ge 1$.

To construct a measurable eigenfunction, put
\[
 h_1(x)=\limsup_{n\to\infty}\frac {1}{\lambda^{n}}\Lop_\phi^n\one(x).
\]
Since the upper limit of a finite sum does not exceed the sum of
the upper limits, $h_1\le\lambda^{-1}\Lop_\phi h_1$. By positivity,
the sequence $\lambda^{-n}\Lop_\phi^n h_1$ is increasing. Moreover,
$C^{-1}\le h_1\le C$, so \eqref{eq:orbit} gives
\[
 C^{-1}\le h_1\le \lambda^{-n}\Lop_\phi^n h_1
 \le C\lambda^{-n}\Lop_\phi^n\one\le C^2.
\]
Thus $h=\lim_{n\to\infty}\lambda^{-n}\Lop_\phi^n h_1$ exists
everywhere. Passing to the limit in the finite sum defining
$\Lop_\phi$ gives $\Lop_\phi h=\lambda h$.
Dividing $h$ by $\nu(h)$, we obtain an invariant density.

This construction is natural in the theory of Markov operators.
Recall that a Markov operator on
$L^1(\nu)$ is a positive linear operator preserving the integral.
Such an operator is a contraction in $L^1(\nu)$.
A density is a nonnegative function of integral one; an invariant
density satisfies $Ph=h$.

The operator $P=\lambda^{-1}\Lop_\phi$ is Markov on $L^1(\nu)$,
because $\nu(Pf)=\nu(f)$ by the dual eigenvalue equation (first on
$C(X)$, then on $L^1(\nu)$). For bounded Borel $F$,
\begin{equation}\label{eq:duality}
 \int F\,Pf\diff\nu=\int P((F\circ T)f)\diff\nu
 =\int(F\circ T)f\diff\nu.
\end{equation}
Thus $Ph=h$ if and only if $h\nu$ is invariant under $T$; in
particular, $P^n\one=d(\nu\circ T^{-n})/d\nu$.

The search for an equivalent finite invariant measure for a
nonsingular transformation goes back to Dowker
\cites{Dowker1951,Dowker1955}, Calder\'on \cite{Calderon1955},
Sucheston \cite{Sucheston1964}, and Maharam \cite{Maharam1969}.
Maharam \cite{Maharam1969}*{Section~2.2(4)} uses the lower limit
of the Radon--Nikodym derivatives.
For general Markov operators, Hern\'andez-Lerma and Lasserre
\cite{HLL1998}*{Theorem~2.2} give the following equivalent conditions:
\begin{enumerate}
 \item $P$ has an invariant density $h>0$ almost everywhere;
 \item for some $f\in L^1_+(\nu)$, $f>0$ almost everywhere,
       $\liminf_n P^nf>0$ almost everywhere;
 \item for some such $f$,
       $\liminf_n n^{-1}\sum_{k=0}^{n-1}P^kf>0$ almost everywhere.
\end{enumerate}
The second condition is much weaker than the bounds
$C^{-1}\le P^n\one\le C$ in \eqref{eq:orbit}.
Its sufficiency follows from an elementary Fatou argument:
for $l=\liminf_n P^nf$ and $l_N=\inf_{n\ge N}P^nf$,
one has $\nu(l)\le\nu(f)$ and $Pl_N\le l_{N+1}$.
Since $l_N\uparrow l$ in $L^1$, $Pl\le l$. Preservation of the
integral forces $Pl=l$; normalization gives an invariant density
if $l$ is nonzero, strictly positive if $l>0$ almost everywhere.
For $A_nf=n^{-1}\sum_{k=0}^{n-1}P^kf$ one has
$PA_nf=(1+1/n)A_{n+1}f-f/n$, so the same lower-limit argument
proves sufficiency of the Ces\`aro criterion.
If the iterates are dominated by an integrable function, the
reverse argument yields $Pu=u$ almost everywhere for
$u=\limsup_n P^nf$.
In particular, Walters' $h_1=\limsup_n P^n\one$ is already a fixed
point almost everywhere. His iteration yields a fixed point everywhere.

\subsection*{Semicontinuous envelopes}
Can this perspective also help with continuity?
The preceding arguments exploit a pair of inequalities
$Pl\le l$ and $u\le Pu$ for pointwise lower and upper limits.
On a compact metric space, a natural additional operation is
to take spatial semicontinuous envelopes. For bounded $v$ define
\[
 v_*(x)=\lim_{r\downarrow0}\inf_{d(x,y)<r}v(y),\qquad
 v^*(x)=\lim_{r\downarrow0}\sup_{d(x,y)<r}v(y).
\]
They are the greatest lower semicontinuous minorant and the
least upper semicontinuous majorant of $v$, respectively.
Walters \cite{W01}*{Section~5} considered such envelopes of
the measurable eigenfunction.

Semicontinuous functions are a classical tool in the theory of
Markov operators on $C(K)$, that is, of positive operators $Q$ with
$Q\one=\one$. Foguel \cite{Foguel1969}*{Theorem~3} characterized the
Markov operators for which every bounded upper semicontinuous
function $g$ with $Qg\ge g$ is constant. Jamison \cite{Jamison1970}
used the upper semicontinuous function
$\limsup\limits_{n\to\infty,\,y\to x}|Q^nf(y)|$ to prove that, for an
irreducible Markov operator, the pointwise convergence $Q^nf\to0$
implies uniform convergence.
The closest precedent is the work of Kornfeld and Lin
\cite{KornfeldLin1997}. They proved that for an irreducible Markov
operator $Q$ on $C(K)$, the additive equation $(I-Q)v=g$ admits a
continuous solution if and only if
$\sup_N\|\sum_{j=0}^{N}Q^jg\|_\infty<\infty$.
Their proof uses Fatou's lemma, semicontinuous envelopes, and a
minimum principle based on irreducibility.

Our approach is a multiplicative counterpart of this construction.
The inequalities for $l,u$ pass to $L=l_*$ and $U=u^*$, and a
maximum principle for $U/L$ replaces preservation of the integral
in the topological setting. We do not assume that $P$ preserves
constants. The existence of a strictly positive continuous fixed
point is itself the conclusion.

\section{A fixed-point criterion for positive operators on \texorpdfstring{$C(K)$}{C(K)}}\label{sec:continuity}

In the setting of iterated function systems, Lau and Ye
\cite{LauYe2001}*{Proposition~3.1} assume the two-sided bound
$A\le\varrho^{-n}T^n\one\le B$ together with the equicontinuity of
the normalized iterates $\{\varrho^{-n}T^nf\}$, and obtain a positive
continuous eigenfunction and the uniform convergence of
$\varrho^{-n}T^nf$. The eigenfunction is found by the
Arzel\`a--Ascoli theorem, as in \cite{W75}. We show that for the
existence of the eigenfunction the two-sided bound alone suffices:
no equicontinuity or compactness assumption is needed.
To the best of our knowledge,
the following criterion for general positive irreducible operators
on $C(K)$ is new.

\begin{theorem}\label{thm:topological}
Let $K$ be a nonempty compact metric space and $P:C(K)\to C(K)$
a positive linear operator, assumed topologically irreducible:
for every $x\in K$ and every nonzero $v\in C(K)_+$ there is
$n\ge0$ with $P^nv(x)>0$. The following are equivalent:
\begin{enumerate}
 \item $Ph=h$ for some strictly positive $h\in C(K)$;
 \item for some $f\in C(K)_+$ and $0<a\le b<\infty$,
 \begin{equation}\label{eq:toporbit}
       a\le P^nf(x)\le b
        \end{equation}
 for all $x$ and all sufficiently large $n$;
 \item condition (2) holds with $f=\one$.
\end{enumerate}
The positive continuous fixed point is unique up to a scalar;
under (2) it can be chosen with $a\le h\le b$.
\end{theorem}

\begin{proof}
By the Riesz representation theorem, $Pf(x)=\int f(y)\,p_x(dy)$
for a finite positive measure $p_x$. Extend $P$ by this formula
to bounded Borel functions. The extension respects bounded
monotone convergence and is Borel measurable by the monotone class
theorem. It preserves upper and lower semicontinuity: a bounded
upper (lower) semicontinuous function is a decreasing (increasing)
limit of continuous functions, and $P$ preserves these limits.

Suppose (2) holds. For sufficiently large $N$, define the bounded
Borel functions
\[
 l_N=\inf_{n\ge N}P^nf,\qquad u_N=\sup_{n\ge N}P^nf.
\]
By positivity, $Pl_N\le P^{n+1}f\le Pu_N$ for every $n\ge N$,
so $Pl_N\le l_{N+1}$ and $u_{N+1}\le Pu_N$.
Since $l_N\uparrow l=\liminf_n P^nf$ and
$u_N\downarrow u=\limsup_n P^nf$, bounded monotone convergence
gives $Pl\le l$ and $u\le Pu$.

Set $L=l_*$ and $U=u^*$. Since $L\le l$, positivity gives
$PL\le Pl\le l$. As $P$ preserves lower semicontinuity,
$PL$ is a lower semicontinuous minorant of $l$.
Since $L$ is the greatest such minorant, we have $PL\le L$.
Similarly, for $U$ we have $U\le PU$.
Consequently,
\[
 a\le L\le U\le b,\qquad PL\le L,\qquad U\le PU.
\]

The upper semicontinuous function $U/L$ attains its maximum
$M>0$ at $x_*\in K$. Then $D(x)=ML(x)-U(x)$ is nonnegative and lower
semicontinuous, with $D(x_*)=0$. Moreover,
\[
 D-PD=ML -U-P(ML-U)=M(L-PL)+(PU-U)\ge0.
\]
Therefore, $D\ge PD\ge P^2D\ge\ldots \ge P^nD\ge 0$, and
hence $P^nD(x_*)=0$ for all $n\ge0$. If $D$ were nonzero,
lower semicontinuity would give a nonzero $v\in C(K)_+$ with
$v\le D$, but irreducibility contradicts $$P^nv(x_*)\le P^nD(x_*)=0$$
for all $n$. Thus $U=ML$. It follows that $L$ is both lower and
upper semicontinuous, hence continuous, and
\[
 ML=U\le PU=MPL\le ML
\]
implies $PL=L$ and $PU=U$. This yields (1) with $h=L$.

For (1)$\Rightarrow$(3), apply $P^n$ to
$h/\max_K h\le\one\le h/\min_K h$. Since $P^nh=h$, we obtain
\[
 \frac{\min_K h}{\max_K h}\le \frac{h(x)}{\max_K h}
 \le P^n\one(x)\le \frac{h(x)}{\min_K h}
 \le \frac{\max_K h}{\min_K h}
\]
for every $x\in K$ and every $n\ge0$.
The implication (3)$\Rightarrow$(2) is immediate.
For uniqueness, repeat the maximum argument with
two positive continuous fixed points in place of $U,L$.
\end{proof}

\begin{remark}\label{rem:normalization}
If $P^*\nu=\nu$ for a probability $\nu$ and $f$ in (2) is a density,
then $\nu(L)\le\nu(l)\le1\le\nu(u)\le\nu(U)$ by Fatou's lemma.
Since $U=ML$, $L\le L/\nu(L)\le U$. Therefore normalization
produces a continuous invariant density still satisfying
$a\le h\le b$. Alternatively, if a bounded measurable function $H$
satisfies $PH=H$ everywhere and $\inf_K H>0$, one can use
$L=H_*$ and $U=H^*$ directly.
\end{remark}

We can now prove the criterion stated in the introduction.

\begin{proof}[Proof of Theorem~\ref{thm:criterion}]
Let $P=\lambda^{-1}\Lop_\phi$. The positivity of $P$ is immediate.
If $v\in C(X)_+$ is nonzero, the open set $\{v>0\}$ meets
$T^{-n}\{x\}$ for some $n$, and hence $P^nv(x)>0$.
Thus $P$ is topologically irreducible. Conditions (1) and (2) of
Theorem~\ref{thm:criterion} are conditions (1) and (3) of
Theorem~\ref{thm:topological} for the operator $P$, and the
uniqueness is the last assertion of that theorem.
\end{proof}

\begin{remark}\label{rem:upgrade}
In the setting of Theorem~\ref{thm:criterion}, let
$P=\lambda^{-1}\Lop_\phi$ and let $\nu$ be a probability with $P^*\nu=\nu$.
If some $h\in L^\infty(\nu)$ satisfies $Ph=h$ and
$0<c\le h\le C$ almost everywhere,
the criterion immediately yields a strictly positive continuous
fixed point of $P$. Indeed, $cP^n\one\le P^nh=h\le CP^n\one$
gives $c/C\le P^n\one\le C/c$ almost everywhere.
These bounds hold everywhere by continuity, since irreducibility
and $P^*\nu=\nu$ imply that $\nu$ has full support.
\end{remark}

\section{Potentials satisfying Bowen's condition}\label{sec:applications}

\begin{proof}[Proof of Theorem~\ref{thm:main}]
Topological exactness implies that every backward orbit is dense.
It also gives Walters' weak specification condition
(\cite{W01}*{Theorem~1.2(i)}), since a finite cover by open balls
of radius $\varepsilon/2$ admits a common iterate mapping each ball
onto $X$. By \cite{W01}*{Theorem~2.16(i),(iv),(v)}, there is a
unique eigenprobability $\nu$, its eigenvalue is
$\lambda=\exp\Prs(T,\phi)$, and \eqref{eq:orbit} holds.
Theorem~\ref{thm:criterion} therefore gives a strictly positive
continuous eigenfunction $h$, unique up to a scalar.
By Remark~\ref{rem:normalization}, the normalization $\nu(h)=1$
gives $C^{-1}\le h\le C$.

By \cite{W01}*{Theorem~2.16(iii)}, for every $f\in C(X)$,
\[
 \frac{\Lop_\phi^n f}{\Lop_\phi^n\one}\longrightarrow\nu(f)
 \quad\text{uniformly on }X.
\]
Taking $f=h$ gives $\lambda^nh/\Lop_\phi^n\one\to1$ uniformly.
Hence $\lambda^{-n}\Lop_\phi^n\one\to h$ uniformly, and multiplying
by the ratio above gives \eqref{eq:uniform}
(see also \cite{W01}*{Corollary~2.17}).
Finally, by \cite{W01}*{Theorem~4.5}, $\mu=h\nu$ is the unique
equilibrium state of $\phi$ and $T$ is exact with respect to $\mu$.
\end{proof}

\begin{proof}[Proof of Corollary~\ref{cor:g}]
Comparing \eqref{eq:bgcyl} at two points in the same $n$-cylinder
gives $\var_n(S_n\phi)\le 2\log C$, so $\phi\in\Bow(X,T)$.
It is well known that every shift-invariant Bowen--Gibbs measure
for $\phi$ is an equilibrium state for $\phi$.
By uniqueness in Theorem~\ref{thm:main}, $\mu=h\nu$. Define
\begin{equation}\label{eq:g}
 g(y)=\frac{e^{\phi(y)}h(y)}{\lambda h(Ty)}.
\end{equation}
Then $g$ is strictly positive and continuous, and
$\sum_{Ty=x}g(y)=1$ by the eigenfunction equation. For $f\in C(X)$,
\[
 \mu(\Lop_{\log g}f)
 =\lambda^{-1}\nu(\Lop_\phi(hf))=\nu(hf)=\mu(f).
\]
Hence $\mu$ is a $g$-measure.
\end{proof}

\begin{remark}
For the existence of a strictly positive continuous eigenfunction in
Theorem~\ref{thm:main}, topological transitivity suffices.
Indeed, by \cite{Reddy} and \cite{PU}*{Theorems~4.3.8 and 4.3.12},
$X$ splits into $p$ clopen sets permuted cyclically by $T$, on each
of which $T^p$ is topologically exact. For $T^p$ with the metric
$d_p$, the $n$-step Bowen metric is $d_{np}$, so $S_p\phi$
satisfies Bowen's condition. The largest of the component pressures
is $\Prs(T^p,S_p\phi)=p\Prs(T,\phi)$. Apply Theorem~\ref{thm:main}
on a component attaining this maximum and extend its positive
continuous eigenfunction $h_0$ by zero to $X$. Then
$P^ph_0=h_0$ for $P=e^{-\Prs(T,\phi)}\Lop_\phi$, so
$h=\sum_{j=0}^{p-1}P^jh_0$ is strictly positive and $Ph=h$.
For $p>1$, however, $P^nh_0$
cycles through disjoint supports, so \eqref{eq:uniform} fails.
\end{remark}

Our results apply to smooth dynamical systems as well as to symbolic
ones. For a $C^1$ expanding map $T$, the Ruelle operator associated
with the geometric potential $\phi=-\log|\det DT|$ is the
Frobenius--Perron operator with respect to Riemannian volume.
Since $S_n\phi=-\log|\det D(T^n)|$, Bowen's condition amounts to
uniformly bounded distortion of the Jacobian of $T^n$ on Bowen balls.
Compare the following result with \cite{W78}*{Theorem~18} under
the stronger $C^2$ assumption.

\begin{corollary}\label{cor:geom}
Let $T$ be a $C^1$ expanding map of a compact Riemannian manifold,
assumed topologically exact, and suppose that
$\phi=-\log|\det DT|$ satisfies Bowen's condition. Then there is a
unique invariant probability absolutely continuous with respect to
Riemannian volume $m$ (normalized to be a probability). Its density is
continuous and strictly positive.
\end{corollary}
\begin{proof}
The change-of-variables formula gives $\Lop_\phi^*m=m$, so
Theorem~\ref{thm:main} gives $\lambda=1$, $\nu=m$ and the
invariant probability $\mu=h m$. It is exact, hence ergodic.
If $\sigma\ll m$ is another invariant probability, then
$\sigma\ll\mu$. By the pointwise ergodic theorem and bounded
convergence, for each $f\in C(X)$ its time averages converge
$\sigma$-almost everywhere to $\mu(f)$, while their integrals
against $\sigma$ equal $\sigma(f)$. Hence $\sigma=\mu$.
\end{proof}

\section{Pair potentials and the Dyson model}\label{sec:dyson}

We first express the criterion of Theorem~\ref{thm:criterion} in
terms of partition functions, and then prove
Theorem~\ref{thm:dysonmain}.

Let $X=A^{\N_0}$ be the full shift over a finite alphabet $A$.
For $\phi\in C(X)$, write
\[
 Z_n(x)=\Lop_\phi^n\one(x)=\sum_{w\in A^n}e^{S_n\phi(wx)}
\]
for the partition function with boundary condition $x$, where $wx$
denotes concatenation. By Theorem~\ref{thm:criterion}, $\Lop_\phi$
has a strictly positive continuous eigenfunction if and only if
\begin{equation}\label{eq:ratio}
 \sup_{n\ge1}\sup_{x,y\in X}\frac{Z_n(x)}{Z_n(y)}<\infty.
\end{equation}
Indeed, the two-sided bounds on $\lambda^{-n}Z_n$ immediately give
\eqref{eq:ratio}. Conversely, let $\Lop_\phi^*\nu=\lambda\nu$ for
a probability $\nu$. Integrating $Z_n(x)\le KZ_n(y)$ separately in
$x$ and in $y$ against $\nu$ and using $\nu(Z_n)=\lambda^n$ gives
$K^{-1}\le\lambda^{-n}Z_n\le K$.

We now take $A=\{-1,+1\}$ and consider a ferromagnetic pair potential
\begin{equation}\label{eq:pair}
 \phi(x)=x_0\sum_{k\ge1}J(k)x_k,\qquad
 J(k)\ge0,\qquad \sum_{k\ge1}J(k)<\infty.
\end{equation}
Here $J$ includes the inverse temperature, so $J(k)=\beta k^{-\alpha}$
for the Dyson potential. Put $r_m=\sum_{k\ge m}J(k)$.
For $w\in A^n$ and $x\in X$, separating the interactions within the
block $w$ from those across its boundary gives
\[
 S_n\phi(wx)=H_n(w)+F_x(w),
 \qquad H_n(w)=\sum_{0\le i<j<n}J(j-i)w_iw_j,
\]
\[
 F_x(w)=\sum_{m=1}^{n}\eta_m(x)\,w_{n-m},\qquad
 \eta_m(x)=\sum_{j\ge0}J(m+j)x_j.
\]
Thus the boundary condition acts on the spin at distance $m$ from
the boundary as an external field $\eta_m(x)$, which does not depend
on $n$. For the constant boundary $+=(+1,+1,\ldots)$ we have
$\eta_m(+)=r_m$, and $|\eta_m(x)|\le r_m$ for every $x$. Taking all
spins in $w$ positive and comparing the two constant boundaries gives
$\var_n(S_n\phi)=2\sum_{m=1}^n r_m$. Thus Bowen's condition amounts
to $\sum_m r_m<\infty$.

Let $Z_n^0=\sum_{w\in A^n}e^{H_n(w)}$ be the partition function with
free boundary and let $\rho_n(w)=e^{H_n(w)}/Z_n^0$. Then
$Z_n(x)/Z_n^0=\rho_n(e^{F_x})$. Since
$e^{\eta s}=\cosh\eta\,(1+s\tanh\eta)$ for $s=\pm1$, expanding the
product over the sites of the block gives
\begin{equation}\label{eq:free}
 \frac{Z_n(x)}{Z_n^0}
 =\Big(\prod_{m=1}^n\cosh\eta_m(x)\Big)
 \sum_B\rho_n\Big(\prod_{m\in B}w_{n-m}\Big)
 \prod_{m\in B}\tanh\eta_m(x).
\end{equation}
Here $B$ ranges over all subsets of $\{1,\ldots,n\}$, and the term
with $B=\varnothing$ equals one. All the correlations in the sum
are nonnegative by Griffiths' first inequality \cite{Griffiths}.

\begin{theorem}\label{thm:dyson}
Let $\phi$ be given by \eqref{eq:pair} with $J$ nonincreasing.
Then, for every $n\ge1$,
\begin{equation}\label{eq:plusbound}
 e^{-r_1}\frac{Z_n(+)}{Z_n^0}\le
 \sup_{x,y\in X}\frac{Z_n(x)}{Z_n(y)}\le\frac{Z_n(+)}{Z_n^0},
 \qquad
 \frac{Z_n(+)}{Z_n^0}\ge\prod_{m=1}^n\cosh r_m .
\end{equation}
Consequently, $\Lop_\phi$ has a strictly positive continuous
eigenfunction if and only if $\sup_n Z_n(+)/Z_n^0<\infty$, and
$\sum_{m\ge1}r_m^2<\infty$ is necessary for the existence of such an
eigenfunction.
\end{theorem}

\begin{proof}
Since $|\eta_m(x)|\le r_m$, we have
\[
 \cosh\eta_m(x)\le\cosh r_m,\qquad
 |\tanh\eta_m(x)|\le\tanh r_m.
\]
By nonnegativity of the correlations, each summand in
\eqref{eq:free} is therefore bounded
in absolute value by the corresponding summand for $x=+$. Hence
$Z_n(x)\le Z_n(+)$. On the other hand, $\rho_n(F_y)=0$ by spin-flip
symmetry, so Jensen's inequality gives $Z_n(y)\ge Z_n^0$.
This proves the upper bound for
the supremum. Keeping only the term $B=\varnothing$ in
\eqref{eq:free} for $x=+$ gives the last inequality in
\eqref{eq:plusbound}.

For the lower bound take $y=(+1,-1,+1,-1,\ldots)$. Since $J$ is
nonincreasing, the alternating series estimate gives
$0\le\eta_m(y)\le J(m)$. Hence $|F_y|\le\sum_{m=1}^nJ(m)\le r_1$ and
$Z_n(y)\le e^{r_1}Z_n^0$, so that
$Z_n(+)/Z_n(y)\ge e^{-r_1}Z_n(+)/Z_n^0$.

The remaining assertions follow from \eqref{eq:ratio} and the fact that
$$\prod_{m=1}^n\cosh r_m\ge1+\frac12\sum_{m=1}^nr_m^2.
$$
\end{proof}

\begin{proof}[Proof of Theorem~\ref{thm:dysonmain}]
For $J(k)=\beta k^{-\alpha}$ with $\beta>0$ and $1<\alpha\le3/2$,
\[
 r_m\ge\beta\int_m^\infty t^{-\alpha}\diff t
 =\frac{\beta}{\alpha-1}m^{1-\alpha}
 \ge\frac{\beta}{\alpha-1}m^{-1/2}.
\]
Thus $\sum_m r_m^2=\infty$, including at $\alpha=3/2$, and
Theorem~\ref{thm:dyson} rules out a strictly positive continuous
eigenfunction.

Any nonnegative continuous eigenfunction must therefore vanish at
some $x\in X$. Since all the weights in $\Lop_\phi$ are strictly
positive, the eigenfunction equation forces it to vanish on the
dense backward orbit of $x$ and hence, by continuity, on all of $X$.
\end{proof}

In particular, for $1<\alpha\le 3/2$ the integrable eigenfunctions
constructed in the uniqueness regime \cites{EFMV,Makh} have no
continuous version. Indeed, let $\nu$ be an eigenprobability with
$\Lop_\phi^*\nu=\lambda\nu$ and suppose that a nonzero nonnegative
eigenfunction in $L^1(\nu)$ at
$\lambda$ has a continuous version $h$. Then $\Lop_\phi h=\lambda h$
almost everywhere, since $\lambda^{-1}\Lop_\phi$ acts on $L^1(\nu)$.
As $\nu$ has full support, both the eigenfunction equation and
$h\ge0$ hold everywhere, contradicting Theorem~\ref{thm:dysonmain}.

Johansson, \"Oberg and Pollicott \cite{JOP}*{Theorem~1} proved that
a strictly positive continuous eigenfunction exists if some
eigenprobability $\nu$ of $\Lop_\phi^*$ satisfies
\[
 \int_X\exp\Big(\sum_{k\ge0}r_{k+1}x_k\Big)\diff\nu(x)<\infty.
\]
The ratio in Theorem~\ref{thm:dyson} is the finite-volume counterpart
of this integral with free boundary. Indeed, reversing the word $w$
preserves $H_n(w)$ and hence $\rho_n(w)$, while it transforms
$F_+(w)=\sum_{m=1}^n r_m w_{n-m}$ into $\sum_{m=1}^n r_m w_{m-1}$.
Thus
\[
 \frac{Z_n(+)}{Z_n^0}
 =\rho_n\Big(\exp\Big(\sum_{k=0}^{n-1}r_{k+1}w_k\Big)\Big).
\]
For nonincreasing $J$, uniform boundedness of these finite-volume
moments is both necessary and sufficient.

For the subcritical model, write $J(k)=\beta J_0(k)$ and let
$\beta_c$ denote the critical inverse temperature for the two-sided
model with couplings $J_0$. If $J_0$ is nonincreasing and
$0<\beta<\beta_c$, then $\Lop_\phi$ has a strictly positive continuous
eigenfunction if and only if $\sum_m r_m^2<\infty$.
Necessity follows from Theorem~\ref{thm:dyson} and sufficiency from
\cite{JOP}*{Theorem~2}, since $\var_m(\phi)=2r_m$ for $m\ge1$.
For $J_0(k)=k^{-\alpha}$ we have $r_m\asymp m^{1-\alpha}$,
giving the sharp threshold $\alpha>3/2$.

\section*{Acknowledgments}

I am grateful to Anders Johansson, Anders Öberg, and Aernout van Enter for
many useful discussions.

Generative AI tools were used for literature searches, the development
and verification of mathematical arguments, and revisions of the exposition.

\end{document}